\documentclass[11pt]{article}

\usepackage[a4paper,margin=1in]{geometry}
\usepackage{amsmath,amssymb,amsthm,mathtools}
\usepackage{array,booktabs,tabularx,needspace}
\usepackage{enumitem}
\usepackage{hyperref}
\usepackage{microtype}

\hypersetup{
  colorlinks=true,
  linkcolor=blue,
  citecolor=blue,
  urlcolor=blue,
  pdftitle={Quasinilpotent generators without nontrivial invariant projections in hyperfinite factors of types II\textinfty{} and III},
  pdfauthor={Tsz-Kin Chan},
  pdfsubject={The relative invariant subspace problem in hyperfinite factors of types II infinity and III}
}
\newtheorem{theorem}{Theorem}[section]
\newtheorem{proposition}[theorem]{Proposition}
\newtheorem{lemma}[theorem]{Lemma}

\theoremstyle{remark}

\numberwithin{equation}{section}
\newcommand{\C}{\mathbb C}
\newcommand{\N}{\mathbb N}
\newcommand{\Z}{\mathbb Z}
\newcommand{\B}{\mathcal B}
\newcommand{\cA}{\mathcal A}
\newcommand{\cF}{\mathcal F}
\newcommand{\cG}{\mathcal G}

\newcommand{\vot}{\mathbin{\overline\otimes}}

\newcommand{\II}{\mathrm{II}}
\newcommand{\III}{\mathrm{III}}
\newcommand{\Lat}{\operatorname{Lat}}
\newcommand{\Proj}{\operatorname{Proj}}
\newcommand{\diag}{\operatorname{diag}}
\newcommand{\one}{\mathbf 1}
\newcommand{\norm}[1]{\lVert#1\rVert}
\newcommand{\ip}[2]{\langle #1,#2\rangle}
\newcommand{\loc}[2]{\href{#1}{#2}}

\title{Quasinilpotent generators without nontrivial invariant projections in hyperfinite factors of types \(\II_\infty\) and \(\III\)}
\author{Tsz-Kin~Chan\thanks{Department of Mathematical Sciences, KAIST, Daejeon,
  34141, Korea \newline email: \href{mailto:tkchan@kaist.ac.kr}{\texttt{tkchan@kaist.ac.kr}}}}
\date{9 December 2026}

\begin{document}

\maketitle

\begin{abstract}
We construct a quasinilpotent contraction \(a\) generating the CAR algebra.
For every hyperfinite factor \(M\) of type \(\II_\infty\) or \(\III\) with
separable predual, there is a unital embedding of the CAR algebra into \(M\)
under which the image of \(a\) generates \(M\) and has only \(0\) and \(1\)
as invariant projections in \(M\). In a direct integral of the signed representations of the coupled-block
construction, every invariant projection of the represented operator that belongs
to the generated von Neumann algebra is central.
Product measures give explicit examples in each subtype, and measured tail
equivalence relations realize every prescribed hyperfinite type \(\III_0\) factor.
\end{abstract}

\section{The relative invariant-subspace problem}

For \(T\) in a complex von Neumann algebra \(M\), write
\[
 \Lat_M(T)=\{p\in\Proj(M):(1-p)Tp=0\}.
\]
This is the lattice in Haagerup's formulation of the relative invariant-subspace
problem \cite[\S6, Problem 6.2]{haa}. For \(M\subseteq\B(H)\), the equation \((1-p)Tp=0\) means
that \(T\) leaves \(pH\) invariant. The stronger condition \(pT=Tp\)
means that \(pH\) reduces \(T\).

\Needspace{10\baselineskip}
\begin{theorem}\label{thm:main}
There is a quasinilpotent contraction \(a\) generating the CAR algebra
\(\cA\simeq\bigotimes_{j\ge1} M_2(\C)\) as a unital \(C^*\)-algebra with
the following property. For each hyperfinite factor \(M\) of type \(\II_\infty\)
or type \(\III\) with separable predual, there is a unital injective
\(*\)-homomorphism \(\iota:\cA\to M\) such that, for \(T=\iota(a)\),
\begin{equation}\label{eq:target}
 W^*(T)=M,\qquad \lim_{k\to\infty}\norm{T^k}^{1/k}=0,\qquad
 \Lat_M(T)=\{0,1\}.
\end{equation}
In particular, \(M\) may be any hyperfinite type \(\III_0\) factor with separable predual.
\end{theorem}

Badea constructs quasinilpotent, quasidiagonal elements of the CAR algebra
with no nontrivial closed invariant subspaces in a product-vector
representation \cite[Propositions 3.3 and 3.5]{badea-qd}. In
Theorem~\ref{thm:main} we choose a single generator of the CAR algebra and
vary its representation to realize each prescribed factor \(M\) with
\(\Lat_M(\iota(a))=\{0,1\}\).

The finite-dimensional input is the coupled-block construction for the
Hilbert-space invariant-subspace problem \cite{claude}. We use the tower
theorem of Badea \cite[Theorem 7.3]{badea} in a family of product-vector
representations. We verify the tower hypotheses in Sections~\ref{sec:tower}
and~\ref{sec:signs}. For the direct integrals of these representations,
Proposition~\ref{prop:mixture} gives
\(\Lat_{M_\nu}(T_\nu)=\Proj(Z(M_\nu))\).
Sections~\ref{sec:products} and~\ref{sec:tail} identify the resulting factors.

OpenAI's weighted-rotation examples lie in the hyperfinite
\(\II_1\) factor \(R\) \cite{oai}. Simply amplifying an operator
\(S\in R\) gives \(S\otimes1\in R\vot\B(\ell^2)\), which commutes
with every projection \(1\otimes q\).

\section{A quasinilpotent generator of the CAR algebra}\label{sec:tower}

We recall the finite data needed for the tower theorem. A block is a
contraction \(t\) on a \(d\)-dimensional Hilbert space \(K\) with \(t^d=0\)
and a cyclic vector. Set \(I_1(t)=\{b\in t^2\C[t]:\norm b\le1\}\).
Since \(t\) is cyclic and nilpotent on a \(d\)-dimensional space, its
minimal polynomial is \(z^d\). Thus each \(b\in I_1(t)\) has a unique
representation \(b=\sum_{j=2}^{d-1}b_jt^j\). Following Badea~\cite{badea}, we define
\[
 L(t)=\max\Big\{1,\ \sup_{b\in I_1(t)}
                     \sum_{j=2}^{d-1}j|b_j|\Big\}.
\]
The empty sum is zero. The coefficient space is finite dimensional, so
\(L(t)<\infty\), and \(L\) is invariant under unitary conjugacy.

\paragraph{Finite step and passage to the limit.}
Given a block \(t\) and \(0<\tau\le1-\norm t\), the finite step supplies
a multiplicity \(D\ge 2d+1\), a cyclic nilpotent contraction \(t'\) on
\(K^D\), and \(\mu>0\). For \(v=(v_0,\ldots,v_{D-1})\in K^D\), define
\(V_-v=\sqrt2\,v_0\) and \(V_+v=\sqrt2\,v_{D-1}\).
The construction satisfies the following three estimates.
\begin{enumerate}
\item \(\norm{t'-t\otimes1}\le\tau\).
\item For \(\norm v,\norm w\le2\) with
\(\norm{V_-v},\norm{V_+w}\ge 1/2\), some \(b\in I_1(t')\) satisfies
\(\operatorname{Re}\ip{bv}{w}\ge\mu\).
\item For \(b_-,b_+\in I_1(t)\), some \(c\in I_1(t')\) is within
\(\Gamma=24L(t)\tau\) in norm of the operator acting as \(b_-\) in the
first slot, \(b_+\) in the last, and zero in the interior slots.
\end{enumerate}
These are the norm, Reach, and Split estimates of \cite[Lemmas 3.1--3.2]{claude}.
The coefficient weights in \(L(t)\) dominate the weights \(j-1\) used there.
Badea's iteration also permits dyadic multiplicities
\cite[Proposition 3.3]{badea-qd}. Here we obtain them by modifying the multiplier list
\(u_0,\ldots,u_{D-1}\) in that construction. It has length \(D\ge2d+1\),
endpoints \(u_0=-1\) and \(u_{D-1}=1\), and \(|u_j|\le\tau\) for
\(0<j<D-1\). It also satisfies \(\prod_j(1-u_jz)\equiv1\bmod z^d\).
Before constructing the new block, we insert zeros immediately before
the final entry until the length \(D\) is a power of two with \(D\ge4\).
This preserves the endpoint values, interior bounds, and polynomial
congruence. With the enlarged list, set
\[
 X=t\otimes 1,\qquad (Yb)_j=u_j t b_j+\tau b_{j-1},\qquad b_{-1}=0 .
\]
If \(e\) is cyclic for \(t\), write \([e]_0\) for \(e\) in slot zero.
The vectors \(g_{ij}=X^iY^j[e]_0\), \(0\le i<d,\ 0\le j<D\), form a
basis by \cite[proof of Lemma 3.2]{claude}. Define \(Jg_{d-1,j}=g_{0,j+1}\)
with \(g_{0,D}=0\), and \(Jg_{ij}=0\) for \(i<d-1\). Then
\[
                 t'=X+\varepsilon J,\qquad
                 0<\varepsilon\le\tau/(1+\norm J).
\]
The proof of \cite[Lemma 3.2]{claude} applies to the enlarged list and
yields a Reach constant \(\mu>0\) for the resulting block.
In particular, the shift in \(Y\) couples consecutive coordinates
throughout the enlarged block.

We use Badea's tower theorem \cite[Definition 6.1 and Theorem 7.3]{badea}
in the following form. Iterate
the three estimates on \(K_m=K_{m-1}^{D_m}\), with block \(t_m\) and
constants \(\tau_m,\mu_m,\Gamma_m\) for step \(m\). If
\begin{equation}\label{eq:tower-axioms}
 \tau_{m+1}\le\tau_m/2,\qquad
 2L(t_m)\tau_{m+1}\le\Gamma_{m+1},\qquad
 \sum_{j>m}\Gamma_j\le\mu_m/4 \quad(m\ge1),
\end{equation}
then on the Hilbert limit with embeddings
\(b\mapsto (b,0,\ldots,0,b)/\sqrt2\), the norm limit of the amplified
blocks has only the trivial closed invariant subspaces.
The theorem applies to any tower satisfying the norm, Reach, and Split
estimates and the schedule~\eqref{eq:tower-axioms}.
Section~\ref{sec:signs} verifies these hypotheses after conjugation by
the endpoint sign unitaries.

\begin{lemma}\label{lem:generator}
At each finite stage \(C^*(1,t)=\B(K)\).
\end{lemma}
\begin{proof}
The operator \((t^*)^{d-1}t^{d-1}\) is a positive scalar multiple of
the rank-one orthogonal projection \(p\) onto \((\ker t^{d-1})^\perp\).
Thus \(p\in C^*(1,t)\). For a unit vector \(v\) in its range,
\(t^{d-1}v\ne0\), so \(v,tv,\ldots,t^{d-1}v\) form a basis of \(K\).
The corresponding rank-one operators \(t^ip(t^*)^j\), \(0\le i,j<d\),
span \(\B(K)\). The same argument applies in dimension one.
\end{proof}

\begin{proposition}\label{prop:gen}
The tower can be chosen so that its norm limit \(a\) in the unital
matrix inductive limit is quasinilpotent and \(C^*(1,a)=\cA\).
\end{proposition}
\begin{proof}
Start with \(K_0=\C,\ t_0=0,\ \tau_0=\mu_0=1\). Write \(d_n=\dim K_n\)
and \(A_n=\B(K_n)\), using the inclusions \(b\mapsto b\otimes1\).
Once \(t_n\) is fixed, form a finite set \(F_n\subset A_n\) by taking
the images of fixed systems of matrix units from \(A_0,\ldots,A_n\).
By Lemma~\ref{lem:generator}, for each \(b\in F_n\) there is a
noncommutative \(*\)-polynomial \(P_{n,b}\) in \(z,z^*\) with
\(P_{n,b}(t_n,t_n^*)=b\).
For a polynomial \(P=\sum_w c_w w\) and contractions \(X,Y\),
telescoping each word gives
\[
 \norm{P(X,X^*)-P(Y,Y^*)}
 \le \Big(\sum_w |c_w|\,|w|\Big)\norm{X-Y}.
\]
Let \(C_n\ge1\) bound this coefficient sum for all the selected
polynomials. Since all constants on the right-hand sides below are determined
before step \(n+1\), we may choose \(\tau_{n+1}>0\) small enough that
\begin{align}
 \tau_{n+1}&\le\tau_n/2,&
 \Gamma_{n+1}:=24L(t_n)\tau_{n+1}
      &\le 2^{-n-3}\min_{0\le j\le n}\mu_j, \label{eq:budget}\\
 2d_n\tau_{n+1}&\le 2^{-n d_n},&
 2C_n\tau_{n+1}&\le 2^{-n}. \label{eq:extra}
\end{align}
Now take the padded finite step. The estimate
\(\norm{t_n}+\tau_{n+1}\le\sum_{j=1}^{n+1}2^{-j}<1\) verifies its norm
hypothesis. For fixed \(m\ge1\), summation of~\eqref{eq:budget} at
indices \(j>m\) gives \(\sum_{j>m}\Gamma_j\le\mu_m/4\).
Thus~\eqref{eq:tower-axioms} holds.

Identify the \(A_n\)'s with their images in \(\cA=\overline{\bigcup_n A_n}\).
Since each multiplicity is a power of two, this is the CAR algebra,
with its \(M_2\) tensor sites grouped into finite intervals. The norm
estimate gives a contraction \(a=\lim t_n\) with
\(\norm{a-t_n}\le2\tau_{n+1}\). Using \(t_n^{d_n}=0\), we obtain
\[
 \norm{a^{d_n}}\le d_n\norm{a-t_n}\le 2^{-n d_n}.
\]
The spectral radius formula gives \(r(a)=0\) by the fast-tower
estimate of \cite[\S8]{badea}. For any fixed matrix unit \(b\) from an
earlier stage and every sufficiently large \(n\),~\eqref{eq:extra} gives
\[
 \norm{P_{n,b}(a,a^*)-b}\le C_n\norm{a-t_n}\le2^{-n}.
\]
Hence \(C^*(1,a)\) contains all local matrix units and therefore equals \(\cA\).
\end{proof}

\section{Changes of sign at the endpoints}\label{sec:signs}

Let \(S=\{-1,1\}^{\N}\). For \(x\in S\) and \(j\ge1\) define the
unit vectors
\[
 h_j(x_j)=\frac{e_0+x_j e_{D_j-1}}{\sqrt2}
       \quad\text{in }\C^{D_j},
 \qquad
 H_x=\bigotimes_{j\ge1}^{\,h_j(x_j)}\C^{D_j}.
\]
Here the superscript denotes the incomplete Hilbert tensor product, the
completion of tensors agreeing with the reference tail outside finitely
many sites. Local matrices act on initial segments, giving a unital
representation \(\pi_x:\cA\to\B(H_x)\).

\begin{lemma}\label{lem:fiber}
For every \(x\in S\), \(\pi_x(a)\) has no proper nonzero closed
invariant subspace in \(H_x\).
\end{lemma}
\begin{proof}
Write \(h_j^+=h_j(1)\), and let \(u_j\) be the diagonal unitary acting as
multiplication by \(x_j\) on \(e_{D_j-1}\) and as the identity on
\(e_0,\ldots,e_{D_j-2}\). Then \(u_j h_j^+=h_j(x_j)\).
For \(U_n=u_1\otimes\cdots\otimes u_n\), the identity
\[
 U_n(b\otimes h_n^+)=(U_{n-1}b)\otimes h_n(x_n)
\]
identifies the all-plus Hilbert limit unitarily with \(H_x\).
Under this identification, \(t_n\) corresponds to \(s_n=U_n^*t_nU_n\),
which satisfies the same tower estimates. The norm estimate is
unchanged since \(U_n=U_{n-1}\otimes u_n\). For the endpoint maps at
level \(n\) we have
\[
 V_-U_n=U_{n-1}V_-,\qquad V_+U_n=x_n U_{n-1}V_+ .
\]
Thus the lower bounds on the two endpoint norms hold for \(U_n v,U_n w\)
whenever they hold for \(v,w\). For \(b\in I_1(t_n)\), one has \(U_n^*bU_n\in I_1(s_n)\) and
\[
 \operatorname{Re}\ip{(U_n^*bU_n)v}{w}
   =\operatorname{Re}\ip{b(U_nv)}{U_nw}.
\]
This proves Reach for \(s_n\) with the same \(\mu_n\).
For Split, let \(b_-,b_+\in I_1(s_{n-1})\) and put
\(c_\pm=U_{n-1}b_\pm U_{n-1}^*\). Then \(c_\pm\in I_1(t_{n-1})\).
Split for \(t_n\) gives \(c\in I_1(t_n)\) within \(\Gamma_n\) of
\(\diag(c_-,0,\ldots,0,c_+)\). Since \(|x_n|^2=1\), conjugating this
diagonal by \(U_n^*(\,\cdot\,)U_n\) gives
\(\diag(b_-,0,\ldots,0,b_+)\). Thus \(U_n^*cU_n\) gives the required
approximation with the same \(\Gamma_n\). Finally
\(L(s_n)=L(t_n)\), so the schedule~\eqref{eq:tower-axioms} holds
with the same constants. The all-plus tower theorem applied to
\((s_n)\), followed by the unitary just constructed, proves the assertion.
\end{proof}

\begin{proposition}\label{prop:mixture}
For any Borel probability \(\nu\) on \(S\), set
\[
  \pi_\nu=\int_S^\oplus\pi_x\,d\nu(x),\qquad
  M_\nu=\pi_\nu(\cA)'',\qquad T_\nu=\pi_\nu(a).
\]
Then \(W^*(T_\nu)=M_\nu\) and
\begin{equation}\label{eq:center}
             \Lat_{M_\nu}(T_\nu)=\Proj(Z(M_\nu)).
\end{equation}
\end{proposition}
\begin{proof}
The unitaries in Lemma~\ref{lem:fiber} identify all fibers with a fixed
separable Hilbert space. A local matrix in these coordinates depends
on finitely many signs, so it defines a measurable field. Norm limits
give the representation for all of \(\cA\). Proposition~\ref{prop:gen}
gives \(W^*(T_\nu)=M_\nu\).

The multiplications by \(L^\infty(S,\nu)\) commute with \(\pi_\nu(\cA)\),
so every member of \(M_\nu\) is decomposable by the direct-integral
commutant theorem \cite[Theorem 4.2]{lledo}. If \(P\in M_\nu\) is an
invariant projection, the equations \(P=P^*=P^2\) and
\((1-P)T_\nu P=0\) hold fiberwise off one null set. By
Lemma~\ref{lem:fiber}, \(P(x)\in\{0,I_{H_x}\}\) there. Pairing with
the unit reference field shows that \(P\) is multiplication by the
indicator of a measurable set. It commutes with all decomposable
operators and belongs to \(M_\nu\), hence is central. Every central
projection reduces \(T_\nu\), giving the reverse inclusion.
\end{proof}

Multiplication by a measurable indicator on the base commutes with
\(\pi_\nu(\cA)\). Such a multiplier is central in \(M_\nu\) precisely
when it belongs to \(M_\nu\). In the next two sections we choose \(\nu\)
so that \(Z(M_\nu)=\C1\).

\section{Product measures and explicit factor types}\label{sec:products}

Write \(D_j=2k_j\), so \(k_j\ge2\). At site \(j\), \(h_j(1)\) and
\(h_j(-1)\) are orthonormal. Choose a unitary
\(\C^{D_j}\simeq\C^2\otimes\C^{k_j}\) taking them respectively to
\(e_+\otimes w_j\) and \(e_-\otimes w_j\), where \(w_j\) is a fixed
unit vector. Then \(\cA\simeq\cF\otimes\cG\), where
\(\cF=\bigotimes_j M_2(\C)\) and \(\cG=\bigotimes_j M_{k_j}(\C)\)
are unital spatial \(C^*\)-tensor products. In these coordinates
\begin{equation}\label{eq:legs}
 H_x\simeq H_x^{(2)}\otimes H^{(k)},\quad
 H_x^{(2)}=\bigotimes_j^{\,e_{x_j}}\C^2,\qquad
 H^{(k)}=\bigotimes_j^{\,w_j}\C^{k_j}.
\end{equation}
The first algebra acts in its product-vector representation \(\rho_x\)
on \(H_x^{(2)}\), and the second in a fixed representation \(\beta\) on
\(H^{(k)}\). The identifications in~\eqref{eq:legs} are measurable,
as can be seen on finite tensors.

\begin{lemma}\label{lem:factorization}
For every Borel probability \(\nu\) on \(S\),
\begin{equation}\label{eq:factor}
  M_\nu\simeq N_\nu\vot\B(\ell^2),\qquad
  N_\nu=\left(\int^\oplus_S\rho_x\,d\nu(x)\right)(\cF)'' .
\end{equation}
If \(\nu=\bigotimes_j (p_j,1-p_j)\) in the order \(+,-\), then
\begin{equation}\label{eq:product}
 N_\nu\simeq\mathop{\overline{\bigotimes}}\limits_{j\ge1}
 (M_2(\C),\omega_j),\qquad
 \omega_j(b)=\operatorname{Tr}\!\big(\diag(p_j,1-p_j)b\big).
\end{equation}
\end{lemma}
\begin{proof}
Since \(H^{(k)}\) is independent of \(x\), the direct integral of
\eqref{eq:legs} is the tensor product of the binary direct integral and
\(H^{(k)}\). The latter Hilbert space is infinite dimensional and
separable. Any operator commuting with the local matrices of \(\cG\)
has scalar compression to the subspace of vectors with prescribed
tail after site \(n\), since the full \(n\)-site matrix algebra acts
there. The subspaces increase, so all these scalars agree and the
compressions converge strongly to the operator. Thus
\(\beta(\cG)''=\B(H^{(k)})\), giving~\eqref{eq:factor}.

In the binary direct integral take the reference section
\(\Omega(x)=\bigotimes_j e_{x_j}\). It is cyclic for \(\cF\).
Indeed a length \(n\) matrix unit \(E_{uv}\), for words \(u,v\)
of length \(n\), sends \(\Omega(x)\) to
\(\one_{[v]}(x)\,e_u\otimes\bigotimes_{j>n} e_{x_j}\).
These sections span a dense subspace. To see this, project each
fiber onto the finite-prefix space with fixed tail after site \(m\).
These projections increase strongly to \(1\). Each resulting vector
section has finitely many coefficient functions in \(L^2(S,\nu)\).
Approximate them by cylinder functions of length \(n\ge m\), and split
into length \(n\) cylinders. On each such cylinder, padding the first
\(m\) coordinates to \(n\) gives a single word \(u\) as above.
For a product measure the vector state on \(b_1\otimes\cdots\otimes b_n\)
is \(\prod_{j=1}^n\omega_j(b_j)\), by independence. Cyclicity identifies
the representation with the GNS representation of this product state,
which proves~\eqref{eq:product}.
\end{proof}

Put \(r_j=(1-p_j)/p_j\), so \(p_j=(1+r_j)^{-1}\). For the single generator \(a\) of Proposition~\ref{prop:gen},
Table~\ref{tab:models} gives the type of \(M_\nu\) for four choices of
product measure. In each case~\eqref{eq:center} determines the
invariant projections of \(T_\nu=\pi_\nu(a)\) in \(M_\nu\).

\begin{table}[ht]
\centering\small
\caption{Product measures realizing the four cases.}\label{tab:models}
\begin{tabularx}{\linewidth}{@{}l >{\raggedright\arraybackslash}X >{\raggedright\arraybackslash}X@{}}
\toprule
Type of \(M_\nu\) & Odds \(r_j=(1-p_j)/p_j\) & Binary factor \(N_\nu\)\\
\midrule
\(\II_\infty\) & \(1\) at all sites & The tracial factor \(R\)\\
\(\III_\lambda,\ 0<\lambda<1\) & \(\lambda\) at all sites & The Powers factor \(R_\lambda\)\\
\(\III_1\) & Alternate \(1/2\) and \(1/3\) & \(R_{1/2}\vot R_{1/3}\)\\
\(\III_0\) & \(2^{-m!}\) for \(2^{m!}\) consecutive sites, for each \(m\ge1\) &
The \(x=0\) model of Sasyk--T\"ornquist\\
\bottomrule
\end{tabularx}
\end{table}

When \(p_j=1/2\) for every \(j\), the product state in~\eqref{eq:product}
is the trace on the CAR algebra. Hence \(N_\nu\simeq R\) and
\(M_\nu\simeq R\vot\B(\ell^2)\), the hyperfinite \(\II_\infty\) factor.
When \(r_j=\lambda\) for every \(j\), with \(0<\lambda<1\), each state
\(\omega_j\) has eigenvalue ratio \(\lambda\), so \(N_\nu\) is the Powers
factor \(R_\lambda\). In the alternating case
regroup the odd and even tensor sites. The ratio
\(\log(1/2)/\log(1/3)\) is irrational, since \(2^a=3^b\) is impossible
for positive integers \(a,b\). The tensor product is therefore the
hyperfinite \(\III_1\) factor \cite[\S1, 1.8--1.9]{hm}.
For the last row, the parameters in \cite[\S3]{st} at \(x=0\) are
\(N_m=2^{m!}\) and \(\ell_m=(\log 2)m!\). The eigenvalue odds are
\(e^{-\ell_m}\) with multiplicity \(N_m\), and type \(\III_0\) follows
from \cite[Remark 3.12]{st}.

Every type \(\III\) factor with separable predual absorbs
\(\B(\ell^2)\) under spatial tensor product. Indeed the unit in a
countably decomposable properly infinite factor can be split into
countably many mutually equivalent copies of itself, yielding the
usual matrix-unit isomorphism. Thus Proposition~\ref{prop:mixture}
gives~\eqref{eq:target} for all the entries in the table. Classification
identifies the first three with every hyperfinite factor of the indicated
type with separable predual \cite{connes76,hm}. Some hyperfinite type \(\III_0\) factors cannot be realized as infinite
tensor products of type I factors \cite{cw}. To realize a prescribed
hyperfinite type \(\III_0\) factor, we now allow more general sign measures.

\section{A prescribed hyperfinite type \texorpdfstring{\(\III_0\)}{III-0} factor}\label{sec:tail}

On \(S\) let \(E_0\) be eventual equality, the orbit relation of the
countable group \(G=\bigoplus_{j\ge1}\Z/2\Z\) which flips finitely many
signs. If \(\nu\) is quasi-invariant under these flips, let \(L(E_0,\nu)\)
denote the untwisted von Neumann algebra of the measured relation.
We first identify the algebra \(N_\nu\) in~\eqref{eq:factor} with \(L(E_0,\nu)\).

\begin{lemma}\label{lem:relation}
For a \(G\)-quasi-invariant probability \(\nu\) on \(S\),
\(N_\nu\simeq L(E_0,\nu)\). In particular \(N_\nu\) is a factor when
\(\nu\) is ergodic for \(E_0\).
\end{lemma}
\begin{proof}
The incomplete product \(H_x^{(2)}\) has an orthonormal basis
\(\{\delta_y:y\,E_0\,x\}\) of words with the same tail as \(x\).
Consequently the binary direct integral is \(L^2(E_0,m_r)\), where
\[
 \int f\,dm_r
    =\int_S\sum_{y\,E_0\,x} f(y,x)\,d\nu(x)
      \qquad (f\ge0).
\]
A prefix matrix unit \(E_{uv}\) replaces \(v\) by \(u\) in the first
coordinate \(y\). Its action is the partial isometry of the graph
\((vz)\mapsto(uz)\). The cylinder diagonal operators generate all
multiplication by \(f(y)\), \(f\in L^\infty(S,\nu)\). Indeed the
two coordinates have the same null sets for their marginals in
the sense of measure class, by countability of \(G\) and
quasi-invariance. Cylinder indicators generate the Borel sets, so
their strong closure gives these multipliers.
Every finite flip is a finite sum of prefix matrix units. Conversely,
\(E_{uv}\) is the flip from prefix \(v\) to prefix \(u\) multiplied on
the right by the prefix-\(v\) indicator. The algebra is therefore
generated by those multipliers and the finite flips acting on \(y\).
This is the Feldman--Moore algebra \(L(E_0,\nu)\) in its left regular
representation on \(L^2(E_0,m_r)\) for the right-counting measure \(m_r\). Its diagonal is Cartan, and its
center consists of the invariant diagonal functions \cite[\S2]{fm}.
\end{proof}

\begin{proposition}\label{prop:allzero}
Given a hyperfinite factor \(M\) of type \(\III_0\) with separable
predual, there is an ergodic, quasi-invariant probability \(\nu\)
on \(S\) for which \(L(E_0,\nu)\simeq M\).
\end{proposition}
\begin{proof}
By Connes' theorem on Krieger factors \cite{connes75,connes76}, choose an
essentially free, ergodic, nonsingular automorphism of a standard
probability space \((X,\mu)\) whose crossed product is \(M\).
On an invariant conull Borel set it is a Borel automorphism. Its
orbit relation \(E\) is hyperfinite and \(M\simeq L(E,\mu)\) with
trivial twist \cite[\S2]{fm}. By the Borel embedding theorem for
hyperfinite relations \cite[Theorems 5.1 and 7.1]{djk}, there is an
injective Borel map \(f:X\to S\) with
\[
             x\,E\,x' \quad\Longleftrightarrow\quad f(x)\,E_0\,f(x').
\]
Its image \(Y\) is Borel and \(f\) is a Borel isomorphism onto \(Y\).
Set \(\eta=f_*\mu\). On \(Y\), the measured relation
\((E_0|Y,\eta)\) is ergodic and quasi-invariant and has algebra \(M\).

To extend the measure class of \(\eta\) to the saturation \(GY\),
enumerate the group
as \((g_j)_{j\ge0}\) with \(g_0=1\) and put
\begin{equation}\label{eq:saturatedmeasure}
                \nu=\sum_{j=0}^{\infty}2^{-j-1}(g_j)_*\eta .
\end{equation}
It is a probability carried by \(GY\). A set is \(\nu\)-null exactly
when all of its inverse translates are \(\eta\)-null, so \(\nu\)
is quasi-invariant. Moreover \(\nu|_Y\) and \(\eta\) have the same
null sets. The identity summand gives \(\eta\ll\nu|_Y\). For the other
direction, if \(B\subset Y\) is \(\eta\)-null, then
\(g_j^{-1}B\cap Y\) is \(\eta\)-null because the restricted flip between
\(Y\cap g_j^{-1}Y\) and \(Y\cap g_jY\) has graph in \(E_0|Y\), whose
measure class is quasi-invariant. Thus every summand in~\eqref{eq:saturatedmeasure} vanishes on \(B\),
giving \(\nu|_Y\ll\eta\).
For a saturated Borel set \(B\), each \(g_j^{-1}B=B\), so the same
formula gives \(\nu(B)=\eta(B\cap Y)\). Since \(B\cap Y\) is invariant
under \(E_0|Y\), this value is \(0\) or \(1\). Countability of \(G\) gives the same conclusion
for sets invariant modulo null sets. Thus \(\nu\) is ergodic.

Let \(L=L(E_0,\nu)\), a factor by Lemma~\ref{lem:relation}, and let
\(p=\one_Y\) in its Cartan diagonal. This projection is nonzero, and
\[
                 p L p\simeq L(E_0|Y,\nu|_Y)\simeq M .
\]
For the corner identity, use the regular representation on \(L^2(E_0,m_r)\)
from \cite[\S2]{fm}. At \((y,x)\in E_0\), the projection \(p\) acts by
multiplication by \(\one_Y(y)\), so compression by \(p\) restricts the
left variable to \(Y\). Multiplication by \(\one_Y(x)\) lies in the
commutant and restricts the right variable to \(Y\). On this nonzero
subspace the corner acts normally and faithfully because \(pLp\) is
a factor. The restricted graph operators and diagonal multipliers
generate exactly the regular algebra of \(E_0|Y\). Equivalence of the
two measures on \(Y\) gives the second isomorphism.

If \(L\) were semifinite, its nonzero corner \(pLp\) would be semifinite.
It follows that \(L\) has type \(\III\). In a type \(\III\) factor with
separable predual every nonzero projection is Murray--von Neumann
equivalent to the identity. Hence \(L\simeq pLp\simeq M\).
\end{proof}

\begin{proof}[Completion of the proof of Theorem~\ref{thm:main}]
For a prescribed \(\III_0\) factor take the measure in
Proposition~\ref{prop:allzero}. Lemmas~\ref{lem:relation}
and~\ref{lem:factorization} identify
\(M_\nu\simeq M\vot\B(\ell^2)\simeq M\). For the other types
use Table~\ref{tab:models}. In each case choose a normal \(*\)-isomorphism \(\Phi:M_\nu\to M\) and
set \(\iota=\Phi\circ\pi_\nu\). This is a unital embedding since the
CAR algebra is simple. For \(T=\iota(a)=\Phi(T_\nu)\), normality gives
\(W^*(T)=\Phi(W^*(T_\nu))=M\), and contractivity preserves spectral
radius zero. Applying \(\Phi\) to the one-sided invariance equation gives
\(\Lat_M(T)=\Phi(\Lat_{M_\nu}(T_\nu))=\{0,1\}\) by~\eqref{eq:center}.
In the type \(\III_0\) case, the corner identifies the isomorphism class
of the factor. The map \(\Phi\) acts on the whole operator \(T_\nu\).
\end{proof}

Since \(\cA\) is an inductive limit of finite-dimensional matrix
algebras, every weak closure \(\pi_\nu(\cA)''\) is hyperfinite.
Extending Theorem~\ref{thm:main} to nonhyperfinite factors would
therefore require a different construction.

\paragraph*{Use of artificial intelligence.}
The author used OpenAI's Codex to help develop and examine the proofs,
check references, draft and revise the exposition, and implement parts
of the construction in Lean~4. The Lean formalization is partial.
The author takes responsibility for the mathematical claims and the text.

\end{document}